\documentclass[12pt]{article}
\usepackage{amssymb,amsthm,amsmath,latexsym}
\usepackage{url}
\usepackage{color}
\usepackage{comment}
\usepackage{lscape}
\usepackage{mathtools}
\usepackage{enumitem}
\usepackage{graphicx}
\newtheorem{thm}{Theorem}
\newtheorem{prop}[thm]{Proposition}
\newtheorem{lem}[thm]{Lemma}
\newtheorem{cor}[thm]{Corollary}
\theoremstyle{remark}

\newcommand{\ZZ}{\mathbb{Z}}
\newcommand{\RR}{\mathbb{R}}

\allowdisplaybreaks

\begin{document}

\title{Extremal odd unimodular lattices in dimension $64$
and extremal Type~I $\ZZ_{2k}$-codes of length $64$}

\author{
Masaaki Harada\thanks{
Research Center for Pure and Applied Mathematics,
Graduate School of Information Sciences,
Tohoku University, Sendai 980--8579, Japan.
email: \protect\url{mharada@tohoku.ac.jp}
}
}

\maketitle

\begin{abstract}
We give the first known examples of extremal odd unimodular
lattices in dimension $64$.
By applying Construction~A to extremal Type~I $\ZZ_{2k}$-codes
of length $64$ for $k\in\{3,4,5,6\}$, we obtain $6$ such lattices
with distinct theta series.
We also show that there exists an extremal Type~I $\ZZ_{2k}$-code
of length $64$ for every positive integer $k$.
\end{abstract}

\begin{quote}

\end{quote}

\section{Introduction}\label{Sec:1}


It is a fundamental problem to determine the largest minimum norm
among all unimodular lattices in dimension $n$.
Mallows, Odlyzko and Sloane \cite{MOS} established an upper bound
on the minimum norm of even unimodular lattices.
By considering the theta series of unimodular lattices and their
shadows, Rains and Sloane~\cite{RS} extended this result to show
that every unimodular lattice $L$ in dimension $n$ satisfies
\begin{equation}\label{eq:RS}
\min(L)\le 2\left\lfloor\frac{n}{24}\right\rfloor+2,
\end{equation}
unless $n=23$, in which case $\min(L)\le 3$.
A unimodular lattice meeting this bound is called \emph{extremal}.

An even unimodular lattice in dimension $n$
exists if and only if $n \equiv 0 \pmod 8$, while
an odd unimodular lattice exists in every dimension.
Gaulter~\cite{Gaulter} showed that every extremal unimodular
lattice in dimension $n\equiv 0\pmod{24}$ is even.
A natural question is whether extremal odd unimodular lattices
exist in dimensions $n\equiv 8,16\pmod{24}$.
In dimension $32$, there are at least $10^7$
nonisomorphic extremal even unimodular lattices~\cite{King},
whereas Conway and Sloane~\cite[Section~3]{CS98} showed that
there are exactly $5$ nonisomorphic extremal odd unimodular
lattices.
In dimension $40$, there are more than
$8.45\times 10^{51}$ nonisomorphic extremal even
unimodular lattices~\cite{Peters}
(see also~\cite[p.~813]{Shimada}) and
at least $16470$ nonisomorphic extremal odd unimodular
lattices~\cite{BBH}.
The situation in dimension $32$ suggests that
extremal odd unimodular lattices may be much rarer
than their even counterparts.

In dimension $64$, Shimada~\cite[Theorem~1.1]{Shimada}
constructed at least $400$ nonisomorphic extremal even
unimodular lattices.
Our first main result concerns the odd case.

\begin{thm}\label{main}
There exist at least $6$ nonisomorphic extremal odd unimodular
lattices in dimension $64$ with distinct theta series.
\end{thm}

We give the first known examples of such lattices
by applying Construction~A to extremal Type~I
$\ZZ_{2k}$-codes of length $64$ for $k\in\{3,4,5,6\}$.
Here a Type~I or Type~II $\ZZ_{2k}$-code $C$ of length $64$
is called \emph{extremal} if its minimum Euclidean weight
attains the upper bound
\begin{equation}\label{eq:bound}
  d_E(C)\leq 12k.
\end{equation}
It was shown in~\cite{HM} that there exists an extremal
Type~II $\ZZ_{2k}$-code of length $64$ for every positive integer $k$.
Our second main result concerns the Type~I case.

\begin{thm}\label{main2}
There exists an extremal Type~I $\ZZ_{2k}$-code of length $64$
for every positive integer $k$.
\end{thm}

\section{Preliminaries}\label{Sec:2}

In this section, we recall the definitions, notation and basic results
used throughout this paper.

\subsection{Unimodular lattices, shadows and theta series}
\label{Subsec:lattices}
A (Euclidean) lattice $L \subset \RR^n$ 
in dimension $n$
is \emph{unimodular} if
$L = L^{*}$, where
the dual lattice $L^{*}$ of $L$ is defined as
\[
L^{*}=
\{ x \in {\RR}^n \mid (x,y) \in \ZZ \text{ for all }
y \in L\}
\]
under the standard inner product $(x,y)$.
A unimodular lattice $L$ is \emph{even} 
if the norm $(x,x)$ of every vector $x$ of $L$ is even,
and \emph{odd} otherwise.
The \emph{minimum norm} $\min(L)$ of 
a unimodular lattice $L$ is the smallest 
norm among all nonzero vectors of $L$.
The \emph{kissing number} of $L$ is the number of vectors of minimum norm in $L$.
Two lattices $L$ and $L'$ are \emph{isomorphic}
if there is an orthogonal matrix $A$ with
$L' = L \cdot A$, where $L \cdot A =\{xA \mid x \in L\}$.
Two unimodular lattices $L$ and $L'$ are \emph{neighbors}
if $|L:L\cap L'|=|L':L\cap L'|=2$.
For a set $X$ of vectors and a positive integer $i$, put
$X_i=\{x\in X\mid (x,x)=i\}$.

Let $L$ be an odd unimodular lattice in dimension $n$.
The \emph{shadow} of $L$ is the set
$S(L)=L_0^*\setminus L$, where $L_0$ denotes
the even sublattice of $L$.
Conway and Sloane~\cite{CS98} studied shadows of
odd unimodular lattices (see also~\cite[p.~440]{SPLAG}).
Since $|L:L_0|=|L_0^*:L|=2$, there are cosets
$\mathcal C_1,\mathcal C_2,\mathcal C_3$ of $L_0$ such that
\begin{equation*}
L_0^*=L_0\sqcup \mathcal C_1\sqcup \mathcal C_2\sqcup \mathcal C_3,
L=L_0\sqcup \mathcal C_2 \text{ and }
S(L)=\mathcal C_1\sqcup \mathcal C_3,
\end{equation*}
where $\sqcup$ denotes a disjoint union.
In particular, $S(L)$ is the nontrivial coset of $L$ in $L_0^*$.
Hence, we have $x\pm y\in L$ for all vectors $x,y\in S(L)$.
If $n\equiv 0\pmod 8$, then $L_0\sqcup\mathcal C_1$ and
$L_0\sqcup\mathcal C_3$ are the two even unimodular neighbors
of $L$~\cite{SPLAG}.

The \emph{theta series} of an odd unimodular lattice $L$ and its shadow $S(L)$
are the formal power series
$\theta_{L}(q) = \sum_{x \in L} q^{(x,x)}$ and
$\theta_{S(L)}(q) = \sum_{x \in S(L)} q^{(x,x)}$, respectively.
Conway and Sloane~\cite{CS98} showed that
when the theta series of an odd unimodular lattice $L$
in dimension $n$
is written as
\begin{equation}
\label{eq:theta}
\theta_L(q)=
 \sum_{j =0}^{\lfloor n/8\rfloor} a_j\theta_3(q)^{n-8j}\Delta_8(q)^j,
\end{equation}
the theta series of the shadow $S(L)$
is written as
\begin{equation}
\label{eq:theta-S}
\theta_{S(L)}(q)= 
\sum_{j=0}^{\lfloor n/8\rfloor}
\frac{(-1)^j}{16^j} a_j\theta_2(q)^{n-8j}\theta_4(q^2)^{8j},
\end{equation}
where
$\Delta_8(q) = q \prod_{m=1}^{\infty} (1 - q^{2m-1})^8(1-q^{4m})^8$,
and $\theta_2(q)$, $\theta_3(q)$ and $\theta_4(q)$ are the Jacobi
theta series~\cite{SPLAG}.

\subsection{Self-dual $\ZZ_{2k}$-codes and Construction~A}

For a positive integer $k$, let $\ZZ_{2k}$ denote
the ring of integers modulo $2k$.
Depending on the context, we use either
$\{0,1,\ldots,2k-1\}$ or $\{0,\pm1,\ldots,\pm(k-1),k\}$
as $\ZZ_{2k}$, using whichever form is more convenient.
A $\ZZ_{2k}$-code $C$ of length $n$
is a $\ZZ_{2k}$-submodule of $\ZZ_{2k}^n$.
A \emph{generator matrix} of a $\ZZ_{2k}$-code $C$ is a matrix
whose rows generate $C$ as a $\ZZ_{2k}$-module.
The \emph{Euclidean weight} of a codeword $x=(x_1,x_2,\ldots,x_n)\in C$
is $\sum_{i=1}^n x_i^2$, where each $x_i$ is taken in
$\{0,\pm1,\ldots,\pm(k-1),k\}$.
The \emph{minimum Euclidean weight} $d_E(C)$ of $C$ is the smallest Euclidean
weight among all nonzero codewords of $C$.
A $\ZZ_{2k}$-code $C$ is \emph{self-dual} if $C=C^\perp$, where
the dual code $C^\perp$ of $C$ is defined as 
\[
C^\perp=
\{ x \in \ZZ_{2k}^n \mid x \cdot y = 0\text{ for all }y \in C\}
\]
under the standard inner product $x \cdot y$. 
A self-dual $\ZZ_{2k}$-code is \emph{Type~II} if 
the Euclidean weight of every codeword is divisible by $4k$,
and is \emph{Type~I} otherwise.
Two $\ZZ_{2k}$-codes are \emph{equivalent} if one can be obtained
from the other by a permutation of coordinates and changes of signs
in some coordinates.
For Type~I $\ZZ_{2k}$-codes of length $64$, the upper
bound~\eqref{eq:bound} follows from~\cite[Eq.~(1)]{H15}
for $k=1,2$, from~\cite[Proposition~3]{GH} for $k=3$
and from~\cite[Lemma~3(a)]{H15} for $k\geq4$.
The same bound holds for Type~II $\ZZ_{2k}$-codes
of length $64$ for every positive integer $k$
(see~\cite[Eq.~(1.1)]{HM}).

Construction~A is a standard method for constructing unimodular
lattices from self-dual codes.
Many unimodular lattices with large minimum norms 
have been obtained by this construction.
If $C$ is a self-dual $\ZZ_{2k}$-code of length $n$, then
the lattice
\[
A_{2k}(C)=
\frac{1}{\sqrt{2k}}\{x \in \ZZ^n \mid (x\bmod 2k) \in C\}
\]
is a unimodular lattice in dimension $n$,
where reduction modulo $2k$ is taken coordinatewise.
The minimum norm of $A_{2k}(C)$ is given by
\begin{equation}\label{eq:min-Ak}
\min(A_{2k}(C))=\min\left\{2k,\frac{d_E(C)}{2k}\right\}.
\end{equation}
Moreover, if $C$ is Type~II (resp.\ Type~I), then
$A_{2k}(C)$ is even (resp.\ odd).
For the above results on Construction~A, see~\cite{BDHO}.
It is clear that equivalent self-dual $\ZZ_{2k}$-codes give rise to
isomorphic unimodular lattices by Construction~A.

\section{Extremal odd unimodular lattices in dimension 64}
\label{Sec:R}

The aim of this section is to complete the proof of
Theorem~\ref{main} by constructing
$6$ extremal odd unimodular lattices in dimension $64$
with distinct theta series.

\subsection{Theta series of an extremal odd unimodular lattice in dimension 64 and its shadow}
\label{Subsec:theta64}

Let $L$ be an extremal odd
unimodular lattice in dimension $64$.
Let
\[
2\alpha=|S(L)_4| \text{ and } 2\beta=|S(L)_2|.
\]
Thus, $\alpha$ and $\beta$ count the pairs $\{x,-x\}$ in $S(L)_4$ and $S(L)_2$,
respectively. 

Since $\min(L)=6$, we can determine $a_0,a_1,\ldots,a_5$
successively by comparing the coefficients of $q^i$
$(0\leq i\leq 5)$ in~\eqref{eq:theta}.
Also, we have $a_8=0$ by~\eqref{eq:theta-S}, since $0\notin S(L)$.
The coefficients of $q^2$ and $q^4$ in $\theta_{S(L)}(q)$
given in~\cite[p.~14]{GH} yield
\[
a_6=512(\alpha+104\beta) \text{ and } a_7=-2^{21}\beta.
\]
Expanding~\eqref{eq:theta} and~\eqref{eq:theta-S}, we obtain
\begin{align}
\begin{split}
\theta_L(q)
  &=1+(1267712+512\alpha+53248\beta)q^6\\
  &\quad +(155713536-8192\alpha-2949120\beta)q^7\\
  &\quad +(9764350848+36864\alpha+87719936\beta)q^8+\cdots,
\end{split}
\label{eq:theta64}\\
\begin{split}
\theta_{S(L)}(q)
  &=2\beta q^2+2\alpha q^4+(2686976-160\alpha-6056\beta)q^6\\
  &\quad +(19520815104+6192\alpha+292864\beta)q^8+\cdots.
\end{split}
\label{eq:shadow64}
\end{align}

If $x,y\in S(L)_2$ and $x\ne\pm y$, then $x+y$ and $x-y$ are
nonzero vectors of $L$, since $S(L)$ is a coset of $L$ in $L_0^*$.
This gives
\[
12\leq (x+y,x+y)+(x-y,x-y)
=2(x,x)+2(y,y)=8,
\]
a contradiction. Thus, we have
\[
\beta\in\{0,1\}.
\]
In particular, the
nonnegativity of the coefficient of $q^6$ in~\eqref{eq:shadow64}
gives 
\begin{align*}
0\leq\alpha\leq16793\text{ if }\beta=0 \text{ and }
0\leq\alpha\leq16755\text{ if }\beta=1.
\end{align*}

\subsection{Four-negacirculant codes and bordered double circulant codes}

An $n \times n$ matrix of the form
\[
\left( \begin{array}{cccccc}
r_0&r_1&r_2& \cdots &r_{n-2} &r_{n-1}\\
\mu r_{n-1}&r_0&r_1& \cdots &r_{n-3}&r_{n-2} \\
\mu r_{n-2}&\mu r_{n-1}&r_0& \cdots &r_{n-4}&r_{n-3} \\
\vdots &\vdots & \vdots &&\vdots& \vdots\\
\vdots &\vdots & \vdots &&\vdots& \vdots\\
\mu r_1&\mu r_2&\mu r_3& \cdots&\mu r_{n-1}&r_0
\end{array}
\right)
\]
is called \emph{circulant} if $\mu=1$ and
\emph{negacirculant} if $\mu=-1$.
Let $I_n$ denote the identity matrix of order $n$.

If  $A$ and $B$ are $n \times n$ negacirculant $\ZZ_{2k}$-matrices, then
a $\ZZ_{2k}$-code with a generator matrix of the form
\begin{equation}\label{eq:4nega}
\left(
\begin{array}{ccc@{}c}
\quad & {I_{2n}} & \quad &
\begin{array}{cc}
A & B \\
-B^T & A^T
\end{array}
\end{array}
\right)
\end{equation}
is called a \emph{four-negacirculant} code.
It is easily verified that the code with generator
matrix~\eqref{eq:4nega} is self-dual if and only if
\begin{equation}\label{eq:4nega-sd}
  AA^T+BB^T=-I_n.
\end{equation}

If $Q$ is an $n\times n$ circulant $\ZZ_{2k}$-matrix, then a $\ZZ_{2k}$-code
with a generator matrix of the form
\begin{equation}\label{eq:bdc}
\left(\begin{array}{cc}
 I_{n+1} & R
\end{array}\right)
\end{equation}
where
\[
R=\left(\begin{array}{cccc}
 a & b & \cdots & b\\
 c & &&\\
 \vdots & &Q&\\
 c & &&\\
\end{array}\right),
\]
is called a \emph{bordered double circulant} code.
It is easily verified that the code with generator
matrix~\eqref{eq:bdc} is self-dual if and only if
\begin{equation}\label{eq:bdc-sd}
RR^T=-I_{n+1}.
\end{equation}

\subsection{Construction from a Type~I $\ZZ_6$-code}
\label{Subsec:construction64}

In our search for four-negacirculant Type~I $\ZZ_6$-codes
of length $64$, we found a code $C_{6,64}$ such that
$A_6(C_{6,64})$ is an extremal odd unimodular lattice in
dimension $64$.

We now give an explicit generator matrix for $C_{6,64}$ and
describe how we determined the minimum norm of $A_6(C_{6,64})$ as follows.
The four-negacirculant $\ZZ_6$-code $C_{6,64}$
has generator matrix~\eqref{eq:4nega}, where $A$ and $B$
are the negacirculant matrices with first rows
\begin{multline*}
r_A=(1,5,0,5,4,0,3,3,3,4,3,5,0,1,2,0)\text{ and }\\
r_B=(3,3,0,0,0,0,3,3,0,0,0,0,0,0,0,0),
\end{multline*}
respectively.
A direct calculation shows that $A$ and $B$ satisfy
\eqref{eq:4nega-sd}.
It follows that $C_{6,64}$ is self-dual.
Moreover, since each row of the generator matrix has
Euclidean weight $90$, $C_{6,64}$ is Type~I.


It follows that $A_6(C_{6,64})$ is an odd unimodular lattice
in dimension $64$.
Using the function \texttt{ShortVectors} in \textsc{Magma}~\cite{Magma},
we verified that $A_6(C_{6,64})$ contains no nonzero vectors
of norm at most $5$.
Together with~\eqref{eq:bound} and~\eqref{eq:min-Ak}, this gives
\[
  6\leq \min(A_6(C_{6,64}))
  \leq \frac{d_E(C_{6,64})}{6}\leq 6.
\]
Hence, we see that $\min(A_6(C_{6,64}))=6$ and $d_E(C_{6,64})=36$.
This proves the following proposition.

\begin{prop}\label{prop:Z6}
\begin{enumerate}
\item
The lattice $A_6(C_{6,64})$ is an extremal odd unimodular lattice
in dimension $64$.
\item
The code $C_{6,64}$ is an extremal Type~I $\ZZ_6$-code
of length $64$.
\end{enumerate}
\end{prop}

In the notation of Section~\ref{Subsec:lattices}, the two even
unimodular neighbors of $A_6(C_{6,64})$ are
\[
L_0\sqcup\mathcal C_1 \text{ and } L_0\sqcup\mathcal C_3,
\]
where $L_0$ denotes the even sublattice of $A_6(C_{6,64})$.
Since $\min(A_6(C_{6,64}))=6$, $L_0$ contains no vectors of norm $2$ or $4$.
Hence, we have
\[
|S(A_6(C_{6,64}))_i|=|(L_0\sqcup\mathcal C_1)_i|
                     +|(L_0\sqcup\mathcal C_3)_i| \quad (i=2,4).
\]
Using \texttt{ShortVectors} in \textsc{Magma}~\cite{Magma}, we found that neither
neighbor contains a vector of norm $2$. One has $128$ vectors of
norm $4$ and the other has none.
Thus, we see that $|S(A_6(C_{6,64}))_2|=0$ and $|S(A_6(C_{6,64}))_4|=128$, giving $(\alpha,\beta)=(64,0)$.
From~\eqref{eq:theta64} and~\eqref{eq:shadow64}, we obtain
\[
\begin{aligned}
\theta_{A_6(C_{6,64})}(q)
 &=1+1300480q^6+155189248q^7+9766710144q^8+\cdots \text{ and }\\
\theta_{S(A_6(C_{6,64}))}(q)
 &=128q^4+2676736q^6+19521211392q^8+\cdots.
\end{aligned}
\]
In particular, the kissing number of $A_6(C_{6,64})$ is $1300480$.

\subsection{Construction from a Type~I $\ZZ_8$-code}
\label{Subsec:construction8}

In our search for bordered double circulant Type~I $\ZZ_8$-codes
of length $64$, we found a code $C_{8,64}$ such that
$A_8(C_{8,64})$ is an extremal odd unimodular lattice in
dimension $64$.

We now give an explicit generator matrix for $C_{8,64}$ and
describe how we determined the minimum norm of $A_8(C_{8,64})$ as follows.
The bordered double circulant $\ZZ_8$-code $C_{8,64}$
has generator matrix~\eqref{eq:bdc}, where
$(a,b,c)=(4,5,3)$ and $Q$ is the circulant matrix with first row
\[
(4,7,7,3,7,5,3,5,7,5,5,3,3,3,5,1,7,3,5,5,5,3,3,1,3,5,3,1,5,1,1).
\]
A direct calculation shows that $R$ satisfies~\eqref{eq:bdc-sd}.
It follows that
$C_{8,64}$ is self-dual.
Moreover, since the first row of the generator matrix has
Euclidean weight $296$, $C_{8,64}$ is Type~I.

It follows that $A_8(C_{8,64})$ is an odd unimodular lattice
in dimension $64$.
Using the function \texttt{ShortVectors} in \textsc{Magma}~\cite{Magma},
we verified that $A_8(C_{8,64})$ contains no nonzero vectors
of norm at most $5$.
Together with~\eqref{eq:bound} and~\eqref{eq:min-Ak}, this gives
\[
  6\leq \min(A_8(C_{8,64}))
  \leq \frac{d_E(C_{8,64})}{8}\leq 6.
\]
Hence, we see that $\min(A_8(C_{8,64}))=6$ and $d_E(C_{8,64})=48$.
This proves the following proposition.

\begin{prop}\label{prop:Z8}
\begin{enumerate}
\item
The lattice $A_8(C_{8,64})$ is an extremal odd unimodular lattice
in dimension $64$.
\item
The code $C_{8,64}$ is an extremal Type~I $\ZZ_8$-code
of length $64$.
\end{enumerate}
\end{prop}

As in Section~\ref{Subsec:construction64}, we determine $|S(A_8(C_{8,64}))_2|$ and $|S(A_8(C_{8,64}))_4|$
by counting the vectors of norms $2$ and $4$ in the two even unimodular
neighbors of $A_8(C_{8,64})$.
Using \texttt{ShortVectors} in \textsc{Magma}~\cite{Magma}, we found that neither
neighbor contains a vector of norm $2$. One has $128$ vectors of
norm $4$ and the other has $4$.
Thus, we see that $|S(A_8(C_{8,64}))_2|=0$ and $|S(A_8(C_{8,64}))_4|=132$,
giving $(\alpha,\beta)=(66,0)$.
From~\eqref{eq:theta64} and~\eqref{eq:shadow64}, we obtain
\[
\begin{aligned}
\theta_{A_8(C_{8,64})}(q)
 &=1+1301504q^6+155172864q^7+9766783872q^8+\cdots \text{ and }\\
\theta_{S(A_8(C_{8,64}))}(q)
 &=132q^4+2676416q^6+19521223776q^8+\cdots.
\end{aligned}
\]
In particular, the kissing number of $A_8(C_{8,64})$ is $1301504$.

\subsection{Construction from a Type~I $\ZZ_{10}$-code}
\label{Subsec:construction10}

In our search for four-negacirculant Type~I $\ZZ_{10}$-codes
of length $64$, we found a code $C_{10,64}$ such that
$A_{10}(C_{10,64})$ is an extremal odd unimodular lattice in
dimension $64$.

We now give an explicit generator matrix for $C_{10,64}$ and
describe how we determined the minimum norm of $A_{10}(C_{10,64})$ as follows.
The four-negacirculant $\ZZ_{10}$-code $C_{10,64}$
has generator matrix~\eqref{eq:4nega}, where $A$ and $B$
are the negacirculant matrices with first rows
\begin{multline*}
r_A=(0,0,0,1,1,3,6,4,5,2,8,5,4,7,2,8)\text{ and }\\
r_B=(5,5,0,5,0,0,5,0,0,5,0,5,5,0,0,0),
\end{multline*}
respectively.
A direct calculation shows that $A$ and $B$ satisfy
\eqref{eq:4nega-sd}.
It follows that $C_{10,64}$ is self-dual.
Moreover, since each row of the generator matrix has
Euclidean weight $310$, $C_{10,64}$ is Type~I.


It follows that $A_{10}(C_{10,64})$ is an odd unimodular lattice
in dimension $64$.
Using the function \texttt{ShortVectors} in \textsc{Magma}~\cite{Magma},
we verified that $A_{10}(C_{10,64})$ contains no nonzero vectors
of norm at most $5$.
Together with~\eqref{eq:bound} and~\eqref{eq:min-Ak}, this gives
\[
  6\leq \min(A_{10}(C_{10,64}))
  \leq \frac{d_E(C_{10,64})}{10}\leq 6.
\]
Hence, we see that $\min(A_{10}(C_{10,64}))=6$ and $d_E(C_{10,64})=60$.
This proves the following proposition.

\begin{prop}\label{prop:Z10}
\begin{enumerate}
\item
The lattice $A_{10}(C_{10,64})$ is an extremal odd unimodular lattice
in dimension $64$.
\item
The code $C_{10,64}$ is an extremal Type~I $\ZZ_{10}$-code
of length $64$.
\end{enumerate}
\end{prop}

As in Section~\ref{Subsec:construction64}, we determine $|S(A_{10}(C_{10,64}))_2|$ and $|S(A_{10}(C_{10,64}))_4|$
by counting the vectors of norms $2$ and $4$ in the two even unimodular
neighbors of $A_{10}(C_{10,64})$.
Using \texttt{ShortVectors} in \textsc{Magma}~\cite{Magma}, we found that neither
neighbor contains a vector of norm $2$. One has $384$ vectors of
norm $4$ and the other has none.
Thus, we see that $|S(A_{10}(C_{10,64}))_2|=0$ and $|S(A_{10}(C_{10,64}))_4|=384$,
giving $(\alpha,\beta)=(192,0)$.
From~\eqref{eq:theta64} and~\eqref{eq:shadow64}, we obtain
\[
\begin{aligned}
\theta_{A_{10}(C_{10,64})}(q)
 &=1+1366016q^6+154140672q^7+9771428736q^8+\cdots \text{ and }\\
\theta_{S(A_{10}(C_{10,64}))}(q)
 &=384q^4+2656256q^6+19522003968q^8+\cdots.
\end{aligned}
\]
In particular, the kissing number of $A_{10}(C_{10,64})$ is $1366016$.

\subsection{Constructions from Type~I $\ZZ_{12}$-codes}
\label{Subsec:construction12}

In our search for four-negacirculant Type~I $\ZZ_{12}$-codes
of length $64$, we found three codes
$C_{12,64,i}$ $(i=1,2,3)$ such that the lattices
$A_{12}(C_{12,64,i})$ are extremal odd unimodular
lattices in dimension $64$ with distinct theta series.

We now give an explicit generator matrix for each $C_{12,64,i}$ and
describe how we determined the minimum norm of $A_{12}(C_{12,64,i})$ as follows.
The four-negacirculant $\ZZ_{12}$-codes $C_{12,64,i}$ $(i=1,2,3)$
have generator matrices~\eqref{eq:4nega} with $A=A_i$ and $B=B_i$,
where $A_i$ and $B_i$ are the negacirculant matrices
with first rows
\begin{align*}
r_{A_1}&=(6,6,0,6,7,0,7,0,9,0,3,6,1,0,10,6),\\
r_{B_1}&=(3,6,6,6,1,6,8,0,0,0,6,6,10,0,8,0),\\
r_{A_2}&=(0,6,1,6,7,0,10,6,5,0,11,0,10,6,5,0),\\
r_{B_2}&=(3,6,4,6,1,0,4,6,2,0,2,0,4,0,2,6),\\
r_{A_3}&=(6,0,0,6,7,6,1,6,3,0,9,6,7,6,10,6)\text{ and }\\
r_{B_3}&=(3,0,0,6,7,6,8,6,6,0,6,0,4,6,2,0),
\end{align*}
respectively.
A direct calculation shows that $A_i$ and $B_i$ satisfy
\eqref{eq:4nega-sd} for each $i\in\{1,2,3\}$.
It follows that $C_{12,64,i}$ is self-dual.
Each row of the generator matrix of $C_{12,64,i}$
has Euclidean weight $516$ if $i=1$, $444$ if $i=2$
and $612$ if $i=3$.
Since all three weights are congruent to $12$
modulo $24$, each of the three codes is Type~I.

It follows that the lattices $A_{12}(C_{12,64,i})$ $(i=1,2,3)$
are odd unimodular lattices in dimension $64$.
Using the function \texttt{ShortVectors} in \textsc{Magma}~\cite{Magma},
we verified that none of the three lattices contains a nonzero
vector of norm at most $5$.
Together with~\eqref{eq:bound} and~\eqref{eq:min-Ak}, this gives
\[
  6\leq \min(A_{12}(C_{12,64,i}))
  \leq \frac{d_E(C_{12,64,i})}{12}\leq 6
  \quad (i=1,2,3).
\]
Hence, we see that $\min(A_{12}(C_{12,64,i}))=6$ and $d_E(C_{12,64,i})=72$
for each $i\in\{1,2,3\}$.
This proves the following proposition.

\begin{prop}\label{prop:Z12}
\begin{enumerate}
\item
The lattices $A_{12}(C_{12,64,i})$ $(i=1,2,3)$ are extremal
odd unimodular lattices in dimension $64$.
\item
The codes $C_{12,64,i}$ $(i=1,2,3)$ are extremal Type~I
$\ZZ_{12}$-codes of length $64$.
\end{enumerate}
\end{prop}

As in Section~\ref{Subsec:construction64}, we determine
$|S(A_{12}(C_{12,64,i}))_2|$ and $|S(A_{12}(C_{12,64,i}))_4|$ by counting the vectors of
norms $2$ and $4$ in the two even unimodular neighbors of $A_{12}(C_{12,64,i})$.
Using \texttt{ShortVectors} in \textsc{Magma}~\cite{Magma}, we found
that none of the $6$ neighbors contains a vector of norm $2$.
For $i=1$ and $3$, one of the two neighbors has $256i$ vectors of
norm $4$ and the other has none. For $i=2$, each of the two
neighbors has $256$ vectors of norm $4$.
Thus, we see that
\[
|S(A_{12}(C_{12,64,i}))_2|=0\text{ and }|S(A_{12}(C_{12,64,i}))_4|=256i,
\]
giving $(\alpha,\beta)=(128i,0)$.
From~\eqref{eq:theta64} and~\eqref{eq:shadow64}, we obtain
\begin{align*}
\theta_{A_{12}(C_{12,64,1})}(q)
 &=1+1333248q^6+154664960q^7+9769069440q^8+\cdots,\\
\theta_{S(A_{12}(C_{12,64,1}))}(q)
 &=256q^4+2666496q^6+19521607680q^8+\cdots,\\[3pt]
\theta_{A_{12}(C_{12,64,2})}(q)
 &=1+1398784q^6+153616384q^7+9773788032q^8+\cdots,\\
\theta_{S(A_{12}(C_{12,64,2}))}(q)
 &=512q^4+2646016q^6+19522400256q^8+\cdots,\\[3pt]
\theta_{A_{12}(C_{12,64,3})}(q)
 &=1+1464320q^6+152567808q^7+9778506624q^8+\cdots\text{ and}\\
\theta_{S(A_{12}(C_{12,64,3}))}(q)
 &=768q^4+2625536q^6+19523192832q^8+\cdots.
\end{align*}
In particular, the kissing numbers of $A_{12}(C_{12,64,i})$
$(i=1,2,3)$ are $1333248$, $1398784$
and $1464320$, respectively.
This proves the following proposition.

\begin{prop}
Three nonisomorphic extremal odd unimodular lattices in dimension
$64$ with distinct theta series are constructed from Type~I
$\ZZ_{12}$-codes by Construction~A.
\end{prop}

Since $A_6(C_{6,64})$, $A_8(C_{8,64})$, $A_{10}(C_{10,64})$ and
$A_{12}(C_{12,64,i})$ $(i=1,2,3)$ have distinct theta series,
they are pairwise nonisomorphic.
This completes the proof of Theorem~\ref{main}.

Since equivalent codes give rise to isomorphic lattices by
Construction~A, we have the following.

\begin{cor}\label{cor:Z12}
There exist at least three inequivalent extremal Type~I
$\ZZ_{12}$-codes of length $64$.
\end{cor}

\section{Extremal Type~I $\ZZ_{2k}$-codes of length $64$}
\label{Sec:C}

In Section~\ref{Sec:R}, we constructed extremal Type~I
$\ZZ_{2k}$-codes of length $64$ for $k\in\{3,4,5,6\}$.
The aim of this section is to complete the proof of
Theorem~\ref{main2} by considering the remaining cases
$k=1,2$ and $k\geq 7$.
In particular, for $k=2$, we construct an extremal
Type~I $\ZZ_4$-code of length $64$
(see Proposition~\ref{prop:Z4}).

\subsection{An extremal Type~I $\ZZ_4$-code}

The four-negacirculant $\ZZ_4$-code $C_{4,64}$
has generator matrix~\eqref{eq:4nega}, where $A$ and $B$
are the negacirculant matrices with first rows
\begin{multline*}
 r_A=(3,2,1,0,1,0,3,2,3,0,2,0,2,0,2,0) \text{ and }\\
 r_B=(3,0,2,0,1,0,2,0,0,0,2,0,0,0,2,0),
\end{multline*}
respectively.
A direct calculation shows that $A$ and $B$ satisfy
\eqref{eq:4nega-sd}.
It follows that $C_{4,64}$ is self-dual.
Moreover, since each row of the generator matrix has
Euclidean weight $44$, $C_{4,64}$ is Type~I.

Using the function \texttt{ShortVectors} in
\textsc{Magma}~\cite{Magma}, we verified that
$A_4(C_{4,64})$ contains no vectors of norm
$1$, $2$, $3$ or $5$.
Thus, $C_{4,64}$ has no codewords of Euclidean
weight $4$, $8$, $12$ or $20$.
By Construction~A, $A_4(C_{4,64})$ contains the following
$128$ vectors of norm $4$:
\[
(\pm 2,0,0,\ldots,0),
(0,\pm 2,0,\ldots,0),\ldots,
(0,0,\ldots,0,\pm 2).
\]
We also verified that $A_4(C_{4,64})$ contains exactly
$128$ vectors of norm $4$.
Since all these vectors correspond to the zero vector of
$C_{4,64}$, it follows that $C_{4,64}$ has no codewords
of Euclidean weight $16$.
Since $C_{4,64}$ is self-dual, the Euclidean weight of
every codeword is divisible by $4$.
Hence, we have $d_E(C_{4,64})\geq 24$.
Together with~\eqref{eq:bound}, this gives
$d_E(C_{4,64})=24$.
This proves the following proposition.

\begin{prop}\label{prop:Z4}
There exists an extremal Type~I $\ZZ_4$-code of length $64$.
\end{prop}

To the best of our knowledge, this is the first example of 
an extremal Type~I $\ZZ_4$-code of length $64$.

\subsection{Preliminary results}

A set $\{f_1,f_2,\ldots,f_n\}$ of $n$ distinct vectors in a lattice $L$ in
dimension $n$ is called an \emph{$r$-frame} of $L$ if
$(f_i,f_j)=r \delta_{ij}$ for all $i,j$, where $\delta_{ij}$ is the
Kronecker delta.
In dimension $64$, we have the following Type~I
analogue of \cite[Lemma~2.1]{HM}.

\begin{lem}\label{lem:frame}
Let $k\geq 3$ be an integer and let $L$ be an extremal
odd unimodular lattice in dimension $64$.
Then $L$ contains a $2k$-frame if and only if there exists
an extremal Type~I $\ZZ_{2k}$-code $C$ of length $64$
such that $A_{2k}(C)$ is isomorphic to $L$.
\end{lem}

\begin{proof}
It is known that a unimodular lattice $L$ contains
a $2k$-frame if and only if there exists a self-dual
$\ZZ_{2k}$-code $C$ such that $A_{2k}(C)$ is isomorphic
to $L$ (see~\cite[Section~II-C]{H15}).
Since $L$ is odd, $C$ is Type~I.
Since $\min(L)=6$, it follows 
from~\eqref{eq:bound}
and~\eqref{eq:min-Ak} that $d_E(C)=12k$.
Hence, $C$ is extremal.
\end{proof}

\begin{lem}[{\cite[Lemma 5.1]{Chapman}}]\label{lem:frame-multiple}
Let $L$ be a lattice in dimension $n\equiv 0\pmod{4}$.
If $L$ contains an $r$-frame, then $L$ contains an $rs$-frame
for every positive integer $s$.
\end{lem}

\begin{lem}[{\cite[Theorem~3.8]{HM}}]\label{lem:form23}
For every prime $p\notin\{2,5,7,23\}$, there exist integers
$a,b,c,d$ satisfying
$a\equiv d\pmod{3}$  and $ b\equiv c\pmod{3}$
such that
\[
 p=\frac{1}{3}(a^2+23b^2+c^2+23d^2).
\]
\end{lem}

\subsection{Proof of Theorem \ref{main2}}

\begin{proof}
The existence of an extremal binary Type~I code of
length $64$ is known (see~\cite[Table~II]{C-S}).
The cases $k=2,3,4,5$ and $6$ follow from
Propositions~\ref{prop:Z4}, \ref{prop:Z6}, \ref{prop:Z8},
\ref{prop:Z10} and~\ref{prop:Z12}, respectively.

Suppose now that $k\geq 7$.
By Lemma~\ref{lem:frame}, it suffices to show that
some extremal odd unimodular lattice in dimension $64$
contains a $2k$-frame.
By Construction~A, $A_{2j}(C_{2j,64})$ contains a $2j$-frame
for each $j\in\{3,4,5\}$.
Hence, by Lemma~\ref{lem:frame-multiple}, the assertion
holds whenever $k$ is divisible by $3$, $4$ or $5$.
Thus, by the same lemma, it suffices to show that
$A_6(C_{6,64})$ contains a $2p$-frame for every prime $p\geq 7$.

To do this,
we use a modification of the construction in
\cite[Proposition~3.6]{HM}. Let $X$, $Y_{17}$ and $Y_{23}$ be
the $16\times16$ negacirculant integer matrices with first rows
\[
\begin{aligned}
 r_X&=(0,0,0,1,0,0,0,1,0,1,0,0,0,1,0,0),\\
 r_{Y_{17}}&=(0,-1,0,3,0,1,0,0,0,-1,0,1,0,0,0,0) \text{ and }\\
 r_{Y_{23}}&=(0,2,0,-3,0,-2,0,0,0,-1,0,1,0,0,0,0),
\end{aligned}
\]
respectively. For $m\in\{17,23\}$, let
\[
 W_m=\begin{pmatrix}X&Y_m\\-Y_m^T&X^T\end{pmatrix}.
\]
A direct calculation shows that
\begin{equation}\label{eq:WW}
 W_m^T=-W_m \text{ and } W_mW_m^T=mI_{32}.
\end{equation}

Let $G$ be the generator matrix of $C_{6,64}$ given in
Section~\ref{Subsec:construction64}, with entries in
$\{0,1,\ldots,5\}$. 
Let $P$ be the $64\times64$ signed permutation
matrix defined by
\[
 (s,t,u,v)P=(s,vJ,t,-uJ)
\]
for all $s,t,u,v\in\ZZ^{16}$, where
$J$ is the $16\times16$ matrix
$\operatorname{diag}(1,-1,\ldots,1,-1)$.
Write
\begin{equation}\label{eq:PG}
 PG^T=
 \begin{pmatrix}
 U\\V
 \end{pmatrix},
\end{equation}
where $U$ and $V$ are $32\times 32$ matrices.
For $m\in\{17,23\}$, a direct calculation shows that
\begin{equation}\label{eq:WUV}
 W_mU\equiv-U\pmod{3} \text{ and }
 W_mV\equiv V\pmod{3}.
\end{equation}

Let $p$ be a positive integer such that
$3p=a^2+mb^2+c^2+md^2$
for some integers $a,b,c,d$ satisfying
$a\equiv d\pmod{3}$ and $b\equiv c\pmod{3}$.
Let
\begin{equation}\label{eq:F}
 F_m=\frac{2}{\sqrt{6}}
 \begin{pmatrix}
 aI_{32}+dW_m & cI_{32}-bW_m\\
 -cI_{32}-bW_m & aI_{32}-dW_m
 \end{pmatrix}P.
\end{equation}
From~\eqref{eq:PG} and~\eqref{eq:F}, we have
\[
 \sqrt{6}F_mG^T=
 2\begin{pmatrix}
 aU+dW_mU+cV-bW_mV\\
 -cU-bW_mU+aV-dW_mV
 \end{pmatrix}.
\]
Since $a\equiv d\pmod{3}$ and $b\equiv c\pmod{3}$,
it follows from~\eqref{eq:WUV} that
\begin{equation}\label{eq:FG}
 \sqrt{6}F_mG^T\equiv
 2\begin{pmatrix}
 (a-d)U+(c-b)V\\
 (b-c)U+(a-d)V
 \end{pmatrix}\equiv O\pmod{6},
\end{equation}
where $O$ denotes the $64\times32$ zero matrix.
Since $G$ is a generator matrix of $C_{6,64}$,
it follows from~\eqref{eq:FG} that the rows of
$\sqrt{6}F_m$, when reduced modulo $6$, belong to
$C_{6,64}^{\perp}$.
By the self-duality of $C_{6,64}$, we have
$C_{6,64}^{\perp}=C_{6,64}$.

Let $f_m$ be any row of $F_m$.
Then we have $\sqrt{6}f_m\in\ZZ^{64}$ and
$(\sqrt{6}f_m\bmod 6)\in C_{6,64}$.
From the definition of Construction~A, we have
\[
 f_m=\frac{1}{\sqrt{6}}(\sqrt{6}f_m)\in A_6(C_{6,64}).
\]
Thus, the rows of $F_m$ belong to $A_6(C_{6,64})$.
Moreover, since $PP^T=I_{64}$, a direct calculation
using~\eqref{eq:WW} and~\eqref{eq:F} shows that
\[
 F_mF_m^T=\frac{2}{3}(a^2+mb^2+c^2+md^2)I_{64}
 =2pI_{64}.
\]
Hence, for each $m\in\{17,23\}$, we conclude that
$A_6(C_{6,64})$ contains a $2p$-frame for every prime $p$
of the form
\begin{equation}\label{eq:p}
 p=\frac{1}{3}(a^2+mb^2+c^2+md^2),
\end{equation}
where $a,b,c,d$ are integers satisfying
$a\equiv d\pmod{3}$ and $b\equiv c\pmod{3}$.

We consider the following two cases.
\begin{itemize}
\item $p\notin\{2,5,7,23\}$:
By Lemma~\ref{lem:form23}, there exist integers
$a,b,c,d$ satisfying
$a\equiv d\pmod{3}$ and $b\equiv c\pmod{3}$
such that
\[
 p=\frac{1}{3}(a^2+23b^2+c^2+23d^2).
\]
Hence, taking $m=23$ in \eqref{eq:p}, we obtain a $2p$-frame
of $A_6(C_{6,64})$ for every prime $p\notin\{2,5,7,23\}$.

\item $p\in\{7,23\}$:
In this case, we take $m=17$.
Both primes can be written in the form
\[
 p=\frac{1}{3}(a^2+17b^2+c^2+17d^2),
\]
where $a,b,c,d$ are integers satisfying
$a\equiv d\pmod{3}$ and $b\equiv c\pmod{3}$.
Namely, we take
\[
 (a,b,c,d)=
 \begin{cases}
 (0,1,-2,0) & \text{if } p=7,\\
 (0,2,-1,0) & \text{if } p=23,
 \end{cases}
\]
(see also~\cite[Lemma~7.2]{HM}).
Thus, $A_6(C_{6,64})$ contains a $14$-frame and a $46$-frame.
\end{itemize}
This completes the proof.
\end{proof}

\section{Remarks}

We used the function \texttt{ShortVectors} in
\textsc{Magma}~\cite{Magma} to count vectors of
specified norms in the $7$ lattices obtained
by Construction~A in Sections~\ref{Sec:R}
and~\ref{Sec:C}, as well as in the $12$ even unimodular
neighbors considered in Section~\ref{Sec:R}.
To speed up these computations, we used LLL reduction
and BKZ reduction to obtain a reduced basis for each lattice.
For each of the $19$ lattices, we verified by exact arithmetic
that the change-of-basis matrix from the original basis to
the reduced basis has integer entries and determinant $\pm1$.
This change of basis considerably reduced the computation time.
For example, verifying that $A_6(C_{6,64})$ contains no vectors
of norm $5$ took approximately $187$ hours with the original
basis and $34$ minutes with the reduced basis.

The generator matrices for the $7$ codes,
together with the original and reduced bases
of the $19$ lattices, are available at
\url{https://doi.org/10.5281/zenodo.25474814}.

\bigskip
\noindent
\textbf{Acknowledgments.}
This work was supported by JSPS KAKENHI Grant Numbers 23K25784 and
25K21995.

\bigskip
\noindent
\textbf{Declaration of Generative AI Use.}
The author used OpenAI's ChatGPT 
(GPT-6.2 Astra and GPT-6.3 Astra) to assist 
in preparing this paper in December 2026.
In particular, the reduced bases described above were
obtained with the assistance of ChatGPT.
The author independently verified all mathematical arguments
and computational results.



\end{document}